\documentclass[11pt,a4paper]{article}
\usepackage[T1]{fontenc}
\usepackage{lmodern}
\usepackage[margin=29mm]{geometry}
\usepackage{amsmath,amssymb,amsthm,mathtools}
\usepackage{microtype}
\usepackage[colorlinks=true,linkcolor=black,citecolor=black,urlcolor=blue]{hyperref}
\usepackage{enumitem}
\numberwithin{equation}{section}
\newtheorem{theorem}{Theorem}[section]
\newtheorem{lemma}[theorem]{Lemma}
\newtheorem{proposition}[theorem]{Proposition}
\newtheorem{corollary}[theorem]{Corollary}
\theoremstyle{remark}
\newtheorem{remark}[theorem]{Remark}
\title{Global existence and uniform bounds for reaction--diffusion systems with super-exponential nonlinearities on bounded domains}
\author{Redouane Douaifia$^{a}$, Salem Abdelmalek$^{b}$\\[4pt]
\small $^{a}$ National Higher School of Telecommunications and Information\\[-1pt]
\small and Communication Technologies -- Abdelhafid Boussouf, Oran, Algeria\\[2pt]
\small $^{b}$ Department of Mathematics, Laboratory (LAMIS),\\[-1pt]
\small Echahid Cheikh Larbi Tebessi University, Tebessa, Algeria}
\date{}
\begin{document}
\maketitle
\begin{abstract}
We investigate a two-component mass-conservative reaction--diffusion system on a smooth bounded convex domain, subject to homogeneous Neumann boundary conditions. The reaction $f(u,v)$ transfers mass from the first component to the second, is nonnegative and locally Lipschitz, and satisfies $f(0,v)=0$. On each bounded strip in the first component it is allowed to grow like $\exp(Zv^\beta)$, with $\beta>0$. When the diffusion coefficient $d_2$ of the receiving component exceeds the diffusion coefficient $d_1$ of the consumed component, we establish global existence and uniform-in-time boundedness under the condition $\beta<d_2/(d_2-d_1)$, without any smallness assumption on the initial data and in arbitrary space dimension. Our argument combines the sharp Gaussian upper estimate of Choulli, Kayser and Ouhabaz with a free-space Gaussian lower estimate on convex domains. Interpolation between three Neumann heat kernels and a dyadic time decomposition then yield a logarithmic estimate for positive heat potentials. In particular, the reaction $ue^{v^2}$ is admissible whenever $d_2<2d_1$. If $d_2\leq d_1$, no growth restriction is necessary. The potential estimate has a homogeneous form with respect to the source amplitude. The proof does not require a positive lower bound on the reaction rate or a Lyapunov functional. We also treat distinct consuming and producing reactions $-F$ and $G$ satisfying $0\leq G\leq AF$ for a constant $A>0$, with a growth restriction on $G$ only. Every bounded solution in these classes converges uniformly to a spatially constant equilibrium.
\end{abstract}
\noindent\textbf{Keywords:} reaction--diffusion systems; global existence; super-exponential growth; Neumann heat kernel; heat potentials; uniform bounds.

\smallskip
\noindent\textbf{2020 MSC:} 35K57, 35B45, 35K08.

\section{Introduction}
Let $\Omega\subset\mathbb R^N$ be a bounded convex domain with smooth boundary, where $N\geq1$. We consider the system
\begin{equation}\label{problem}
\left\{\begin{aligned}
\partial_t u-d_1\Delta u&=-f(u,v),&& (t,x)\in(0,\infty)\times\Omega,\\
\partial_t v-d_2\Delta v&=f(u,v),&& (t,x)\in(0,\infty)\times\Omega,\\
\partial_\nu u=\partial_\nu v&=0,&& (t,x)\in(0,\infty)\times\partial\Omega,\\
u(0,x)&=u_0(x),&&x\in\Omega,\\
v(0,x)&=v_0(x),&&x\in\Omega.
\end{aligned}\right.
\end{equation}
Here $d_1,d_2>0$, $\nu$ is the outward unit normal, $f:[0,\infty)^2\to[0,\infty)$ is locally Lipschitz continuous and satisfies $f(0,v)=0$ for all $v\geq0$, and the initial data are nonnegative and belong to $L^\infty(\Omega)$. The reaction has a conservative transfer structure: the amount removed from the first component is exactly the amount added to the second. Nevertheless, unequal diffusion coefficients prevent the sum $u+v$ from satisfying a closed scalar heat equation.

The classical study of the conservative transfer system includes the polynomial-growth result of Masuda \cite{Masuda} and the subexponential-growth extension of Haraux and Youkana \cite{HarauxYoukana}. Barabanova \cite{Barabanova} developed an exponential Lyapunov functional under a smallness condition on the initial consumed component. Further Lyapunov constructions were developed by Kouachi and Youkana \cite{KouachiYoukana}. For broader perspectives on positivity, balance laws and mass control, see Martin and Pierre \cite{MartinPierre} and Pierre \cite{PierreSurvey}. Heat-kernel methods for ignition systems were developed by Herrero, Lacey and Vel\'azquez \cite{Herrero}; Kanel and Kirane \cite{KanelKirane} studied exponential nonlinearities in systems with a balance law and diffusion matrices more general than the diagonal setting here. The hypotheses on diffusion, reaction structure and boundary conditions in these works must be distinguished when comparing their conclusions.

Rebiai and Benachour \cite[Theorem~2.1, Corollary~2.2 and Remark~2.3]{Rebiai} treated distinct consuming and producing terms $-F$ and $G$, with growth $G\leq C\varphi(u)e^{\alpha v^\beta}$, $\beta\geq1$, and a compensating inequality $G\leq\psi(v)F$ where $v^{\beta-1}\psi(v)$ has a finite limit at infinity. Their result therefore includes super-exponential growth, but in the strictly conservative example $F=G=ue^{\alpha v^\beta}$, $u>0$, one must have $\psi(v)\geq1$, which is incompatible with their finite-limit assumption when $\beta>1$. In Remark~2.3 they explicitly identify this conservative super-exponential problem as challenging in the literature available at that time. Our results address a diffusivity-dependent portion of this regime and, in the extension to distinct reactions, replace the decay requirement on $\psi$ by a constant comparison $G\leq AF$, at the expense of restrictions on geometry and, for $d_2>d_1$, on the growth exponent. Neither result subsumes the other in full.

The recent work of Douaifia and Abdelmalek \cite{DouaifiaAbdelmalek2026} investigates optimal exponential coercivity within a class of universal local monotone Lyapunov densities for a conservative transfer system with distinct diffusivities. Such limitations concern the admissible densities, not a threshold for global solvability of the partial differential equations. The present approach is based instead on positive heat potentials. Recently, Wang \cite{Wang2026} established uniform bounds in the whole space for a thermo-diffusive system allowing reaction rates of the form $\exp(Zv^\beta)$ with $\beta<d_2/(d_2-d_1)$ when $d_2>d_1$. His approach uses a decomposition of the heat potential and parabolic bounded mean oscillation estimates.

The purpose of the present work is to establish the corresponding diffusivity-dependent range on a bounded convex domain with homogeneous Neumann conditions by a different potential estimate. The Gaussian exponent in the upper estimate of Choulli, Kayser and Ouhabaz \cite[Theorem 1.1(2), p.~432]{CKO} is essential: its polynomial prefactor can be absorbed at an arbitrarily small loss in the exponent. Convexity provides a matching lower bound by comparison with the free heat kernel. We introduce an auxiliary heat kernel with diffusivity larger than both physical diffusivities. A pointwise kernel interpolation, followed by a dyadic decomposition of the time integral, yields a sublinear power of a logarithm of the source amplitude. This estimate permits a direct closure of the nonlinear a priori bound. In contrast to the whole-space setting, long heat evolution times are treated here using the positivity and boundedness of the Neumann kernel on a bounded connected domain.

We do not claim that the diffusivity threshold is new in the whole-space setting or that it is optimal. Our aim is to give a direct bounded-domain proof and to isolate the underlying heat-potential inequality, which does not require the source to have a prescribed reaction form.

\section{Main results}
Throughout the paper, $S_d(t)=e^{td\Delta_N}$ denotes the Neumann heat semigroup, and $\|\cdot\|_\infty$ denotes the $L^\infty(\Omega)$ norm. We write $Q_T=(0,T)\times\Omega$. All constants below may depend on the indicated fixed parameters but not on the time horizon $T$.

\begin{theorem}\label{thm:main}
Suppose $\Omega$ is a bounded convex domain with smooth boundary, $u_0,v_0\in L^\infty(\Omega)$ are nonnegative, and $f:[0,\infty)^2\to[0,\infty)$ is locally Lipschitz with $f(0,v)=0$ for all $v\geq0$. Assume one of the following conditions:
\begin{enumerate}[label=(\roman*)]
\item $0<d_2\leq d_1$, with no upper growth restriction on $f$;
\item $0<d_1<d_2$ and there exists $\beta>0$ such that for every $M>0$ there are constants $C_M,Z_M>0$ satisfying
\begin{equation}\label{growth}
f(u,v)\leq C_M\exp(Z_Mv^\beta),\qquad 0\leq u\leq M,\quad v\geq0,\qquad
\beta<\frac{d_2}{d_2-d_1}.
\end{equation}
\end{enumerate}
Then \eqref{problem} possesses a unique global nonnegative mild solution, classical for positive times, in the class of solutions bounded on compact time intervals. Moreover,
\begin{equation}\label{uniform}
\sup_{t\geq0}\bigl(\|u(t)\|_\infty+\|v(t)\|_\infty\bigr)<\infty.
\end{equation}
The bound depends only on the domain, the diffusion coefficients, the initial $L^\infty$ norms and, in case (ii), the constants in \eqref{growth} for $M=\|u_0\|_\infty$ when $M>0$.
\end{theorem}

\begin{corollary}\label{cor:quadratic}
For $f(u,v)=ue^{v^2}$, the conclusion of Theorem~\ref{thm:main} holds for every $0<d_2<2d_1$. In particular, no smallness condition on either initial component is required.
\end{corollary}

In condition (ii), only the growth bound on the strip $0\leq u\leq\|u_0\|_\infty$ is used, since the maximum principle bounds the consumed component by its initial maximum. In particular, the original product form $f(u,v)=ug(v)$ with $g(v)\leq C_g e^{Zv^\beta}$ is included by taking $C_M=MC_g$ and $Z_M=Z$ for $M>0$. No separability or monotonicity of $f$ is required.

The main tool is the following estimate, formulated independently of the reaction--diffusion system. For $q\geq0$, define
\begin{equation}\label{potential}
\mathcal P_d[q](t,x)=\int_0^t S_d(t-s)q(s,\cdot)(x)\,ds.
\end{equation}

\begin{theorem}[Logarithmic heat-potential estimate]\label{thm:potential}
Let $\Omega$ be a smooth bounded convex domain, $0<d_1<d_2$, $0<\theta<d_1/d_2$, and $q\in L^\infty(Q_T)$ be nonnegative. If
\begin{equation}\label{Pbounded}
\|\mathcal P_{d_1}[q]\|_{L^\infty(Q_T)}\leq M,
\end{equation}
then, for every $0<\delta\leq1$,
\begin{equation}\label{logdelta}
\|\mathcal P_{d_2}[q]\|_{L^\infty(Q_T)}
\leq \delta\|q\|_{L^\infty(Q_T)}
+C M\left(1+\log\frac1\delta\right)^{1-\theta}.
\end{equation}
Here $C$ depends only on $\Omega,N,d_1,d_2,\theta$. Consequently, if $M>0$ and $Q=\|q\|_{L^\infty(Q_T)}$,
\begin{equation}\label{logestimate}
\|\mathcal P_{d_2}[q]\|_{L^\infty(Q_T)}
\leq CM\left(1+\log\left(1+\frac{Q}{M}\right)\right)^{1-\theta}.
\end{equation}
If $M=0$, then $q=0$ almost everywhere and both potentials vanish. In particular, taking $M=\|\mathcal P_{d_1}[q]\|_{L^\infty(Q_T)}$ gives a bound homogeneous of degree one in the source $q$.
\end{theorem}

\section{Neumann heat-kernel estimates and interpolation}
\subsection{The upper estimate of Choulli--Kayser--Ouhabaz}
Let $h(t,x,y)$ be the kernel of $S_1(t)=e^{t\Delta_N}$. For $d>0$, the kernel of $S_d(t)$ is $K_d(t,x,y)=h(dt,x,y)$. By \cite[Theorem~1.1(1), p.~432 and Proposition~2.1, p.~434]{CKO}, the Neumann semigroup is symmetric, positivity preserving and contractive on $L^p(\Omega)$, $1\leq p\leq\infty$. Since $\Delta_N1=0$, it preserves constants. In particular,
\begin{equation}\label{markov}
 S_d(t)f\geq0\quad(f\geq0),\qquad
 \|S_d(t)f\|_\infty\leq\|f\|_\infty,\qquad
 \int_\Omega K_d(t,x,y)\,dy=1.
\end{equation}

\begin{lemma}[Gaussian upper bound]\label{lem:upper}
For every $d>0$, $L>0$ and $\varepsilon\in(0,1)$ there exists $C_{\varepsilon,d,L}>0$ such that
\begin{equation}\label{upper}
K_d(t,x,y)\leq C_{\varepsilon,d,L}t^{-N/2}
\exp\left(-\frac{(1-\varepsilon)|x-y|^2}{4dt}\right),
\qquad 0<t\leq L,\quad x,y\in\Omega.
\end{equation}
The convexity of $\Omega$ is not needed for this upper bound if $\Omega$ is a bounded Lipschitz domain.
\end{lemma}
\begin{proof}
Set $V_\Omega(x,r)=|B(x,r)\cap\Omega|$. The ambient space $\mathbb R^N$ satisfies volume doubling and the Gaussian heat-kernel estimate required in \cite[(1.3), p.~431]{CKO}. The domain volume condition of \cite[(1.4), p.~432]{CKO} holds with exponent $N$ for bounded Lipschitz domains. For the convex domains considered here it also follows directly: whenever $0<r\leq s$, the homothety of ratio $r/s$ about $x$ sends $B(x,s)\cap\Omega$ into $B(x,r)\cap\Omega$. Hence
\begin{equation}\label{doubling}
 V_\Omega(x,s)\leq (s/r)^N V_\Omega(x,r).
\end{equation}
Taking $D>\operatorname{diam}(\Omega)$ and $s=\max\{r,D\}$ gives
\begin{equation}\label{volume}
 V_\Omega(x,r)\geq |\Omega|\min\{r/D,1\}^N.
\end{equation}
For general bounded Lipschitz domains the same conclusion holds up to a positive constant, by their volume condition. All hypotheses of \cite[Theorem~1.1(2), p.~432]{CKO} are thus satisfied. In the Euclidean case the ambient distance is $|x-y|$, so that theorem yields
\begin{equation}\label{cko}
 h(s,x,y)\leq
 \frac{C}{[V_\Omega(x,\sqrt{s})V_\Omega(y,\sqrt{s})]^{1/2}}
 \left(1+\frac{|x-y|^2}{4s}\right)^N
 \exp\left(-\frac{|x-y|^2}{4s}\right),\qquad s>0.
\end{equation}
For $0<s\leq dL$, \eqref{volume} bounds the volume prefactor in \eqref{cko} by $C_{d,L}s^{-N/2}$. Moreover, for any $\varepsilon\in(0,1)$,
\[
 A_{N,\varepsilon}:=\sup_{z\geq0}(1+z)^N e^{-\varepsilon z}<\infty.
\]
Taking $z=|x-y|^2/(4s)$ and using $(1+z)^N e^{-z}\leq A_{N,\varepsilon}e^{-(1-\varepsilon)z}$, we obtain
\[
 h(s,x,y)\leq C s^{-N/2}\exp\left(-\frac{(1-\varepsilon)|x-y|^2}{4s}\right).
\]
Substitution of $s=dt$ proves \eqref{upper}, with the factor $d^{-N/2}$ included in the constant.
\end{proof}

\subsection{A matching lower estimate on convex domains}
\begin{lemma}[Two-sided bounds]\label{lem:gaussian}
For each $d>0$, $L>0$ and $\varepsilon\in(0,1)$, there exists $C>0$ such that for $0<t\leq L$ and $x,y\in\Omega$,
\begin{equation}\label{gaussian}
\begin{aligned}
 (4\pi dt)^{-N/2}\exp\left(-\frac{|x-y|^2}{4dt}\right)
 &\leq K_d(t,x,y)\\
 &\leq C t^{-N/2}\exp\left(-\frac{(1-\varepsilon)|x-y|^2}{4dt}\right).
\end{aligned}
\end{equation}
For every $a>0$ there also exist $c_a,C_a>0$ (depending on $d$) such that
\begin{equation}\label{long}
 c_a\leq K_d(t,x,y)\leq C_a,\qquad t\geq a,\quad x,y\in\Omega.
\end{equation}
\end{lemma}
\begin{proof}
The upper bound is Lemma~\ref{lem:upper}. For the lower bound, define the free heat kernel
\[
 G_d(t,x,y)=(4\pi dt)^{-N/2}\exp\left(-\frac{|x-y|^2}{4dt}\right).
\]
Convexity implies $(x-y)\cdot\nu(x)\geq0$ for $x\in\partial\Omega$ and $y\in\Omega$. Consequently,
\[
 \partial_{\nu_x}G_d(t,x,y)
 =-\frac{(x-y)\cdot\nu(x)}{2dt}G_d(t,x,y)\leq0.
\]
To avoid a singular initial datum, take $\varphi\in C_c^\infty(\Omega)$, $\varphi\geq0$, and define
\[
 w(t,x)=\int_\Omega G_d(t,x,y)\varphi(y)\,dy,
 \qquad z(t,x)=S_d(t)\varphi(x).
\]
Both functions solve the heat equation in $\Omega$ and have initial value $\varphi$. Their difference $W=z-w$ satisfies
\[
 W_t-d\Delta W=0,\qquad \partial_\nu W=-\partial_\nu w\geq0,
 \qquad W(0,\cdot)=0.
\]
With $W_-=\max\{-W,0\}$, integration by parts gives
\[
 \frac12\frac{d}{dt}\int_\Omega W_-^2\,dx
 +d\int_\Omega |\nabla W_-|^2\,dx
 =-d\int_{\partial\Omega}\partial_\nu W\,W_-\,d\sigma\leq0.
\]
Thus $W_-=0$, so $z\geq w$. Testing against arbitrary nonnegative $\varphi$ and using continuity of the kernels in the interior gives $K_d(t,x,y)\geq G_d(t,x,y)$ for every $t>0$. See also \cite{Pascu} for the convex-domain lower estimate.

At any fixed time $a>0$, \eqref{gaussian} yields a strictly positive uniform lower bound and a finite upper bound, since $\Omega$ is bounded. For $t>a$, the semigroup identity
\[
 K_d(t,x,y)=\int_\Omega K_d(t-a,x,z)K_d(a,z,y)\,dz
\]
and \eqref{markov} propagate both bounds to all $t\geq a$, proving \eqref{long}.
\end{proof}

\begin{remark}[Why the Gaussian exponent matters]\label{rem:sharp}
We use Theorem~1.1(2) of \cite{CKO}, rather than its Corollary~1.2 (p.~432), which gives an exponent $-|x-y|^2/(8t)$ for the unit-diffusivity kernel. The polynomial prefactor in \eqref{cko} permits the exponent $-(1-\varepsilon)|x-y|^2/(4t)$ for arbitrarily small $\varepsilon>0$. It is this flexibility that preserves the full interpolation range $0<\theta<d_1/d_2$. Using the weaker exponent from Corollary~1.2 alone in the following argument would instead restrict the range to $\theta<d_1/(2d_2)$. In particular, it would not suffice to treat $f(u,v)=ue^{v^2}$ when $d_1<d_2$.
\end{remark}

\subsection{Interpolation between three kernels}
\begin{lemma}[Interpolation and time shift]\label{lem:interp}
Let $0<d_1<d_2$ and $0<\theta<d_1/d_2$. There exist $d_3>d_2$, $\ell>0$ and $C>0$ such that
\begin{equation}\label{interpolation}
 K_{d_2}(t,x,y)\leq C K_{d_1}(t,x,y)^\theta K_{d_3}(t,x,y)^{1-\theta},\quad 0<t\leq1,
\end{equation}
and
\begin{equation}\label{shift}
 K_{d_3}(\tau,x,y)\leq C K_{d_1}(\tau+\ell a,x,y),\quad
 0<a\leq1,\quad a\leq\tau\leq2a.
\end{equation}
\end{lemma}
\begin{proof}
Choose $\varepsilon$ and $d_3$ successively so that
\[
 0<\varepsilon<1-\frac{\theta d_2}{d_1},\qquad
 d_3>\max\left\{d_2,\frac{1-\theta}{(1-\varepsilon)/d_2-\theta/d_1}\right\}.
\]
These choices ensure that
\begin{equation}\label{choice}
 \frac{\theta}{d_1}+\frac{1-\theta}{d_3}<\frac{1-\varepsilon}{d_2}.
\end{equation}
By the lower bound in \eqref{gaussian},
\begin{align*}
 K_{d_1}(t,x,y)^\theta K_{d_3}(t,x,y)^{1-\theta}
 &\geq c t^{-N/2}\exp\left[-\frac{|x-y|^2}{4t}
 \left(\frac\theta{d_1}+\frac{1-\theta}{d_3}\right)\right],
\end{align*}
where $c=(4\pi)^{-N/2}d_1^{-N\theta/2}d_3^{-N(1-\theta)/2}$. Comparing this with the upper bound \eqref{upper} at diffusivity $d_2$ proves \eqref{interpolation} by \eqref{choice}.

Next take $\ell>0$ so large that $d_1(1+\ell/2)\geq d_3/(1-\varepsilon)$. If $a\leq\tau\leq2a$, then
\[
 1+\frac\ell2\leq\frac{\tau+\ell a}{\tau}\leq1+\ell.
\]
Writing $s=\tau+\ell a$, we have $(1-\varepsilon)/(d_3\tau)\geq1/(d_1s)$. The upper estimate at diffusivity $d_3$ and the exact lower estimate at diffusivity $d_1$ therefore give
\[
 \frac{K_{d_3}(\tau,x,y)}{K_{d_1}(s,x,y)}
 \leq C(s/\tau)^{N/2}\leq C(1+\ell)^{N/2}.
\]
Here $\tau\leq2$ and $s\leq2+\ell$, so the constants are independent of $a,\tau,x,y$. This proves \eqref{shift}.
\end{proof}

\section{Proof of the logarithmic potential estimate}
\begin{proof}[Proof of Theorem~\ref{thm:potential}]
Set $Q=\|q\|_{L^\infty(Q_T)}$. We work for almost every $t\in(0,T)$ and $x\in\Omega$; all the estimates below are uniform in $t,x$. Time integrals over empty intervals are understood to vanish.

\medskip\noindent\textit{Step 1: Control on a single dyadic interval.}
For $0<a\leq1$, Lemma~\ref{lem:interp}, positivity of $q$ and the semigroup property give
\begin{align*}
\int_{[a,2a]\cap(0,t)} S_{d_3}(\tau)q(t-\tau)(x)\,d\tau
&\leq C\int_{[a,2a]\cap(0,t)} S_{d_1}(\tau+\ell a)q(t-\tau)(x)\,d\tau\\
&\leq C S_{d_1}(\ell a)\mathcal P_{d_1}[q](t,x)\leq CM.
\end{align*}
Covering $[\delta,1]$ by at most $1+\lceil\log_2(1/\delta)\rceil$ intervals of the form $[a,2a]$, and using positivity, we obtain
\begin{equation}\label{dyadic}
\int_{[\delta,1]\cap(0,t)} S_{d_3}(\tau)q(t-\tau)(x)\,d\tau
\leq CM\left(1+\log\frac1\delta\right).
\end{equation}

\medskip\noindent\textit{Step 2: Interpolation of the intermediate-time potential.}
Denote $E=[\delta,1]\cap(0,t)$. By \eqref{interpolation} and H\"older's inequality on $E\times\Omega$,
\begin{align*}
\int_E S_{d_2}(\tau)q(t-\tau)(x)\,d\tau
&\leq C\left(\int_E S_{d_1}(\tau)q(t-\tau)(x)\,d\tau\right)^\theta\\
&\quad\times\left(\int_E S_{d_3}(\tau)q(t-\tau)(x)\,d\tau\right)^{1-\theta}.
\end{align*}
Indeed, the interpolated integrand is $(K_{d_1}q)^\theta(K_{d_3}q)^{1-\theta}$. Combining \eqref{Pbounded} and \eqref{dyadic} yields
\begin{equation}\label{middle}
\int_E S_{d_2}(\tau)q(t-\tau)(x)\,d\tau
\leq CM\left(1+\log\frac1\delta\right)^{1-\theta}.
\end{equation}

\medskip\noindent\textit{Step 3: Short and long evolution times.}
Contractivity implies
\begin{equation}\label{short}
\int_0^{\min(\delta,t)}S_{d_2}(\tau)q(t-\tau)(x)\,d\tau\leq\delta Q.
\end{equation}
On the other hand, \eqref{long} implies $K_{d_2}(\tau,x,y)\leq C K_{d_1}(\tau,x,y)$ for $\tau\geq1$. Hence
\begin{equation}\label{large}
\int_{[1,\infty)\cap(0,t)} S_{d_2}(\tau)q(t-\tau)(x)\,d\tau
\leq C\mathcal P_{d_1}[q](t,x)\leq CM.
\end{equation}
Adding \eqref{middle}, \eqref{short} and \eqref{large}, taking the essential supremum and absorbing the constant term into the logarithmic factor proves \eqref{logdelta}. If $M>0$, choose $\delta=M/(M+Q)$ in \eqref{logdelta}. Then $\delta Q\leq M$ and $\log(1/\delta)=\log(1+Q/M)$, so absorption of $M$ into the logarithmic factor yields \eqref{logestimate}. If $M=0$, conservation of the integral by $S_{d_1}$ and Fubini's theorem give $\int_0^t\int_\Omega q(s,x)\,dx\,ds=0$ for almost every $t\in(0,T)$. Nonnegativity then implies $q=0$ almost everywhere on $Q_T$.
\end{proof}

\section{Global existence and uniform boundedness}\label{sec:global}
\subsection{Local existence and basic bounds}
Standard semilinear parabolic theory (see \cite{Henry,MartinPierre}) gives a unique maximal mild solution on $[0,T_{\max})$ with the variation-of-constants formula. For completeness, local solvability for bounded data follows by applying the contraction mapping theorem to the Duhamel map on a ball in $L^\infty(Q_T)^2$, using local Lipschitz continuity of the reaction and the semigroup contraction. The reaction can be extended locally Lipschitz continuously outside the nonnegative quadrant, and quasi-positivity ensures nonnegativity by the comparison principle. Equivalently, a shifted Duhamel iteration with a sufficiently large positive diagonal shift preserves nonnegativity. On every compact positive-time interval of local existence the right-hand sides are bounded. Parabolic $L^p$ regularity for finite $p$ and parabolic Sobolev embedding yield H\"older continuity of $u,v$ there; local Lipschitz continuity of the reaction preserves H\"older continuity. Interior and Neumann boundary Schauder regularity then give classical solutions for positive times (using the smooth boundary). For merely bounded initial data the initial trace is understood in $L^p(\Omega)$ for finite $p$, rather than necessarily in the uniform norm.

The same local construction gives the continuation criterion
\begin{equation}\label{continuation}
T_{\max}<\infty\ \Longrightarrow\
\limsup_{t\uparrow T_{\max}}(\|u(t)\|_\infty+\|v(t)\|_\infty)=\infty.
\end{equation}
Set $M=\|u_0\|_\infty$, $K=\|v_0\|_\infty$ and $q=f(u,v)$. Since $q\geq0$, comparison yields $0\leq u(t)\leq M$. Adding the two equations and integrating using the Neumann condition gives
\begin{equation}\label{mass}
\int_\Omega (u(t)+v(t))\,dx=\int_\Omega(u_0+v_0)\,dx.
\end{equation}
Moreover, integrating the first equation gives
\begin{equation}\label{sourceL1}
\int_0^t\int_\Omega q(s,x)\,dx\,ds
=\int_\Omega (u_0-u(t))\,dx\leq\|u_0\|_{L^1(\Omega)}.
\end{equation}
The more useful estimate is pointwise. Duhamel's formula reads
\begin{equation}\label{duhamel}
\begin{aligned}
u(t)&=S_{d_1}(t)u_0-\mathcal P_{d_1}[q](t),\\
v(t)&=S_{d_2}(t)v_0+\mathcal P_{d_2}[q](t).
\end{aligned}
\end{equation}
Thus for every $0<t<T_{\max}$,
\begin{equation}\label{P1}
0\leq\mathcal P_{d_1}[q](t)\leq M,\qquad
0\leq v(t)\leq K+\mathcal P_{d_2}[q](t).
\end{equation}

\subsection{The regime \texorpdfstring{$d_1<d_2$}{d1 < d2}}
Fix $T<T_{\max}$ and let $R_T=\|v\|_{L^\infty(Q_T)}$. If $M=0$, then $u\equiv0$ and $q=f(0,v)=0$, so $v(t)=S_{d_2}(t)v_0$. Hence assume $M>0$. By \eqref{growth},
\[
\|q\|_{L^\infty(Q_T)}\leq C_M e^{Z_MR_T^\beta}.
\]
Choose $\theta$ such that
\begin{equation}\label{theta}
\max\{0,1-1/\beta\}<\theta<d_1/d_2.
\end{equation}
Such a $\theta$ exists precisely under the strict growth condition \eqref{growth}. Applying Theorem~\ref{thm:potential} with $\delta=e^{-Z_MR_T^\beta}$, which belongs to $(0,1]$, and using \eqref{P1} gives
\begin{align*}
R_T&\leq K+C_M+CM(1+Z_MR_T^\beta)^{1-\theta}\\
&\leq C_0+C_1R_T^{\beta(1-\theta)},
\end{align*}
where, using $(1+x)^a\leq1+x^a$ for $x\geq0$ and $0<a<1$, one can take
\[
C_0=K+C_M+CM,\qquad C_1=CM Z_M^{1-\theta}.
\]
By \eqref{theta}, $\sigma=\beta(1-\theta)\in(0,1)$. If $R_T>2C_0$, then $R_T/2\leq C_1R_T^\sigma$. In either case we conclude
\begin{equation}\label{Rbound}
R_T\leq\max\left\{2C_0,(2C_1)^{1/(1-\sigma)}\right\}.
\end{equation}
This is independent of $T<T_{\max}$. Together with $\|u(t)\|_\infty\leq M$, the continuation criterion \eqref{continuation} proves global existence and \eqref{uniform}.

\subsection{The regime \texorpdfstring{$d_2\leq d_1$}{d2 <= d1}}
If $d_1=d_2$, the sum $u+v$ solves the homogeneous Neumann heat equation. Thus $\|u(t)+v(t)\|_\infty\leq\|u_0+v_0\|_\infty$.

If $d_2<d_1$, choose $\varepsilon\in(0,1)$ such that $(1-\varepsilon)/d_2\geq1/d_1$. Applying Lemma~\ref{lem:gaussian} with $L=1$ gives $K_{d_2}(t,x,y)\leq C K_{d_1}(t,x,y)$ for $0<t\leq1$. The same comparison follows from \eqref{long} for $t\geq1$. Consequently \eqref{P1} implies
\begin{equation}\label{ordered}
0\leq v(t,x)\leq K+C\mathcal P_{d_1}[q](t,x)\leq K+CM.
\end{equation}
No assumption on the growth of $f$ has been used. Again the continuation criterion proves the claim, completing the proof of Theorem~\ref{thm:main}.

\section{Applications and further consequences}
\subsection{An extension to weighted mass control}
\begin{theorem}[Distinct consuming and producing terms]\label{thm:weighted}
Under the same domain, boundary and initial-data assumptions as in Theorem~\ref{thm:main}, consider
\begin{equation}\label{weighted-system}
\left\{\begin{aligned}
 u_t-d_1\Delta u&=-F(u,v),\\
 v_t-d_2\Delta v&=G(u,v),\\
 \partial_\nu u=\partial_\nu v&=0,\\
 (u,v)|_{t=0}&=(u_0,v_0).
\end{aligned}\right.
\end{equation}
Let $F,G:[0,\infty)^2\to[0,\infty)$ be locally Lipschitz, $F(0,v)=0$, and suppose that there exists a constant $A>0$ such that
\begin{equation}\label{weighted-compare}
G(u,v)\leq AF(u,v)\qquad(u,v\geq0).
\end{equation}
If $d_2\leq d_1$, impose no growth restriction. If $d_2>d_1$, assume that for every $M>0$ there are $C_M,Z_M>0$ such that
\begin{equation}\label{weighted-growth}
G(u,v)\leq C_Me^{Z_Mv^\beta},\qquad 0\leq u\leq M,\quad v\geq0,
\quad 0<\beta<\frac{d_2}{d_2-d_1}.
\end{equation}
Then there exists a unique global nonnegative mild solution, classical for positive times, satisfying \eqref{uniform}. No growth restriction on $F$ is needed. The bound is independent of time and depends only on the parameters in Theorem~\ref{thm:main}, with the strip-growth constants now those of $G$, and on $A$.
\end{theorem}
\begin{proof}
Local existence, positivity and the continuation criterion follow as in Section~\ref{sec:global}, since \eqref{weighted-compare} also implies $G(0,v)=0$. Put $M=\|u_0\|_\infty$, $K=\|v_0\|_\infty$, $q_F=F(u,v)$ and $q_G=G(u,v)$. As before, $0\leq u\leq M$ and Duhamel's formula yields
\[
0\leq\mathcal P_{d_1}[q_F](t)\leq M,\qquad
v(t)=S_{d_2}(t)v_0+\mathcal P_{d_2}[q_G](t).
\]
Positivity and \eqref{weighted-compare} imply
\begin{equation}\label{weighted-potential}
0\leq\mathcal P_{d_1}[q_G](t)\leq A\mathcal P_{d_1}[q_F](t)\leq AM.
\end{equation}
If $M=0$, both reactions vanish along the solution and $v$ solves the heat equation. For $M>0$ and $d_2>d_1$, fix $T<T_{\max}$, set $R_T=\|v\|_{L^\infty(Q_T)}$, and choose $\theta$ as in \eqref{theta}. By \eqref{weighted-growth}, $\|q_G\|_{L^\infty(Q_T)}\leq C_Me^{Z_MR_T^\beta}$. Using \eqref{logdelta} with $\delta=e^{-Z_MR_T^\beta}$ and the bound \eqref{weighted-potential}, we obtain
\[
R_T\leq K+C_M+CAM(1+Z_MR_T^\beta)^{1-\theta}.
\]
This closes exactly as in \eqref{Rbound} because $\beta(1-\theta)<1$. For $d_2\leq d_1$, the direct kernel comparison from Section~\ref{sec:global} gives $\mathcal P_{d_2}[q_G]\leq C\mathcal P_{d_1}[q_G]\leq CAM$ (with $C=1$ for equal diffusivities). In both cases the bound is uniform in $T<T_{\max}$, and continuation proves the result.
\end{proof}
The condition \eqref{weighted-compare} implies the weighted mass inequality
\[
\frac{d}{dt}\int_\Omega(Au+v)\,dx=\int_\Omega(G-AF)\,dx\leq0.
\]
It includes both the conservative case $F=G$ and the mass-dissipative case $G\leq F$. It is not a mere assumption on the spatial integral of the reaction; the pointwise comparison is essential to \eqref{weighted-potential}.

For instance, $F=u(1+v)^m e^{v^2}$ and $G=ue^{v^2}$, with $m\geq0$, satisfy \eqref{weighted-compare} for $A=1$. Theorem~\ref{thm:weighted} applies for $d_2<2d_1$ without a smallness condition, including $0\leq m<1$, for which the compensation hypothesis of \cite{Rebiai} with $\beta=2$ does not hold. For $m>1$, the result of \cite{Rebiai} instead applies without the same diffusivity restriction. This illustrates the complementary nature of the two approaches.
\subsection{Super-exponential reaction rates}
For $f(u,v)=ue^{v^\beta}$ with $\beta>1$ and $d_2>d_1$, condition \eqref{growth} is equivalent to
\begin{equation}\label{ratio}
\frac{d_2}{d_1}<\frac{\beta}{\beta-1}.
\end{equation}
Together with the ordered-diffusivity case, this proves Corollary~\ref{cor:quadratic} and gives the following sufficient conditions:
\begin{center}
\begin{tabular}{ll}
\hline
Reaction term & Sufficient condition for global boundedness\\
\hline
$ue^v$ & all $d_1,d_2>0$\\
$ue^{v^{3/2}}$ & $d_2<3d_1$\\
$ue^{v^2}$ & $d_2<2d_1$\\
$ue^{v^3}$ & $d_2<\tfrac32d_1$\\
$ue^{v^\beta}$, $\beta>1$ & $d_2<\tfrac\beta{\beta-1}d_1$\\
\hline
\end{tabular}
\end{center}
All conditions are independent of the dimension and of the size of the nonnegative bounded initial data. The constants in the bounds, however, may depend on both.

The general strip-growth assumption also permits nonseparable or nonmonotone reactions, for example:
\begin{center}
\begin{tabular}{ll}
\hline
Reaction term & Sufficient condition for global boundedness\\
\hline
$ue^{uv^2}$ & $d_2<2d_1$\\
$u^2e^{(1+u)v^3}$ & $d_2<\tfrac32d_1$\\
$ue^{v^2}\sin^2(uv)$ & $d_2<2d_1$\\
$u(1+v)^ue^{v^2}$ & $d_2<2d_1$\\
\hline
\end{tabular}
\end{center}
Each reaction is nonnegative, locally Lipschitz and vanishes at $u=0$. On $0\leq u\leq M$, the first three growth bounds follow by replacing $u$ in the exponent and the prefactors by their upper bounds (and using $\sin^2(uv)\leq1$). For the last example use $M\log(1+v)\leq Mv\leq M(1+v^2)/2$. Thus the stated exponents are valid on every bounded strip.

\subsection{Uniform convergence to equilibrium}
\begin{proposition}[General large-time behavior]\label{prop:general-asymp}
Under the assumptions of Theorem~\ref{thm:main}, there exist constants $u_\infty,v_\infty\geq0$ such that
\begin{equation}\label{general-convergence}
\lim_{t\to\infty}\bigl(\|u(t)-u_\infty\|_\infty+\|v(t)-v_\infty\|_\infty\bigr)=0,
\end{equation}
\begin{equation}\label{general-equilibrium}
u_\infty+v_\infty=\frac{1}{|\Omega|}\int_\Omega(u_0+v_0)\,dx,\qquad f(u_\infty,v_\infty)=0.
\end{equation}
Under the assumptions of Theorem~\ref{thm:weighted}, the convergence \eqref{general-convergence} also holds. In this case $F(u_\infty,v_\infty)=G(u_\infty,v_\infty)=0$ and
\[
Au_\infty+v_\infty\leq\frac{1}{|\Omega|}\int_\Omega(Au_0+v_0)\,dx.
\]
\end{proposition}
\begin{proof}
We give the proof for Theorem~\ref{thm:weighted}, taking $F=G=f$ for the conservative case. The uniform bound and continuity of $F,G$ on the bounded solution range give $q_F,q_G\in L^\infty((0,\infty)\times\Omega)$. Integrating the first equation and using nonnegativity shows that
\[
\int_0^\infty\int_\Omega q_F\,dx\,ds\leq\|u_0\|_{L^1(\Omega)},\qquad
\int_0^\infty\int_\Omega q_G\,dx\,ds\leq A\|u_0\|_{L^1(\Omega)}.
\]
Thus both sources are also integrable over space-time. Denote spatial averaging by $\Pi w=|\Omega|^{-1}\int_\Omega w\,dx$, viewed as a constant function, and set $B_d(t)=S_d(t)(I-\Pi)$. On the connected bounded smooth domain the Neumann spectral gap, the bounded heat kernel at time one and contractivity imply
\[
\|B_d(t)\|_{\infty\to\infty}\leq C e^{-ct}\quad(t\geq0),
\]
for some $C,c>0$. Indeed, for $t\geq1$ factor the semigroup into a time-one $L^2$-to-$L^\infty$ smoothing operator and the mean-zero $L^2$ evolution, and use $L^\infty\subset L^2$ on $\Omega$. Also, for each $\varepsilon>0$, $\sup_{\tau\geq\varepsilon}\|B_d(\tau)\|_{1\to\infty}\leq C_\varepsilon$ by \eqref{long} and the bounded averaging operator.

For either source $q=q_F$ or $q_G$, split its mean-zero Duhamel integral at $s=t/2$ and $s=t-\varepsilon$ for $t>2\varepsilon$. The three contributions satisfy
\begin{align*}
\left\|\int_0^{t/2}B_d(t-s)q(s)\,ds\right\|_\infty
 &\leq (C/c)e^{-ct/2}\|q\|_{L^\infty},\\
\left\|\int_{t/2}^{t-\varepsilon}B_d(t-s)q(s)\,ds\right\|_\infty
 &\leq C_\varepsilon\int_{t/2}^\infty\|q(s)\|_{L^1(\Omega)}\,ds,\\
\left\|\int_{t-\varepsilon}^{t}B_d(t-s)q(s)\,ds\right\|_\infty
 &\leq 2\varepsilon\|q\|_{L^\infty}.
\end{align*}
Here the source norms without a spatial subscript are space-time essential suprema. First let $t\to\infty$ with $\varepsilon$ fixed, then let $\varepsilon\downarrow0$. Together with the decay of the initial mean-zero heat evolution, Duhamel's formula implies $\|u(t)-\Pi u(t)\|_\infty+\|v(t)-\Pi v(t)\|_\infty\to0$.

The mean of $u$ is nonincreasing and bounded below, while that of $v$ is nondecreasing and bounded above. They therefore converge to constants $u_\infty,v_\infty$, proving \eqref{general-convergence}. By continuity, $q_F(t,\cdot)\to F(u_\infty,v_\infty)$ and $q_G(t,\cdot)\to G(u_\infty,v_\infty)$ uniformly. A strictly positive limit would contradict space-time integrability, so both limits vanish. The weighted mass inequality gives the claimed limiting inequality, and conservation of mass in the case $F=G=f$ gives \eqref{general-equilibrium}.
\end{proof}

\subsection{Exponential convergence for uniformly positive consumption per unit mass}
\begin{proposition}\label{prop:asymp}
Under the assumptions of Theorem~\ref{thm:main}, suppose in addition that there exists $c_*>0$ such that $f(u,v)\geq c_*u$ for all $0\leq u\leq M=\|u_0\|_\infty$ and $v\geq0$. Then
\[
\|u(t)\|_\infty\leq Me^{-c_*t},\qquad
\left\|v(t)-\frac1{|\Omega|}\int_\Omega(u_0+v_0)\,dx\right\|_\infty\leq C_\eta e^{-\eta t},
\]
for any $0<\eta<\min\{c_*,d_2\lambda_1\}$, where $\lambda_1>0$ is the first positive Neumann eigenvalue of $-\Delta$.
\end{proposition}
\begin{proof}
The first bound follows from the scalar comparison principle. By the uniform bound on $v$, the solution remains in a compact rectangle. Local Lipschitz continuity of $f$ and $f(0,v)=0$ therefore give $0\leq f(u,v)\leq L u$ on that rectangle for some $L>0$. Consequently $\|q(t)\|_\infty\leq LM e^{-c_*t}$. Let $\Pi f=|\Omega|^{-1}\int_\Omega f\,dx$, interpreted as a constant function. The Neumann semigroup on a bounded connected smooth domain satisfies $\|S_{d_2}(t)(I-\Pi)\|_{\infty\to\infty}\leq C e^{-ct}$ for some $c>0$. Indeed, the spectral gap on mean-zero $L^2$ functions, the bounded kernel at time one and contractivity for short times yield this estimate. Applying $I-\Pi$ to \eqref{duhamel} therefore gives
\[
\|v(t)-\Pi v(t)\|_\infty\leq C e^{-ct}\|v_0\|_\infty+C\int_0^t e^{-c(t-s)}e^{-c_*s}\,ds\longrightarrow0.
\]
The semigroup estimate above holds with $c=d_2\lambda_1$ by the time-one factorization in the preceding proof. For $0<\eta<\min\{c,c_*\}$, the convolution is bounded by $C_\eta e^{-\eta t}$, since after extracting $e^{-\eta t}$ the remaining integral is bounded by $1/(c-\eta)$. Finally, \eqref{mass} gives $|\Pi v(t)-\Pi(u_0+v_0)|=\Pi u(t)\leq Me^{-c_*t}$. This proves the assertion.
\end{proof}
For $f(u,v)=ue^{v^2}$ one can take $c_*=1$.

\section{Conclusion and limitations}
A bounded positive heat potential at diffusivity $d_1$ controls the heat potential at a larger diffusivity through the logarithmic estimate \eqref{logdelta}. In the conservative transfer system this bound closes whenever $\beta(1-\theta)<1$ for some $\theta<d_1/d_2$. The resulting proof of global boundedness works without small initial data and without an exponential Lyapunov functional. The homogeneous estimate \eqref{logestimate} makes the dependence on the source amplitude explicit. The same mechanism extends to distinct reactions with weighted mass control $G\leq AF$, imposing a strip-growth bound on $G$ only. Uniform boundedness, together with the integrability of the sources, also yields convergence to constant equilibria without a positive lower bound on the reaction.

The endpoint $\beta=d_2/(d_2-d_1)$ is not covered: the argument requires a strict interpolation margin and a strictly sublinear power in \eqref{Rbound}. For $f(u,v)=ue^{v^2}$ this leaves $d_2\geq2d_1$ unresolved by the present method. Failure of the sufficient condition is not evidence of finite-time blow-up. The upper estimate from \cite{CKO} is available on bounded Lipschitz domains. In this proof convexity is retained specifically to justify the matching Gaussian lower bound; the potential argument also applies wherever analogous matching small-time Gaussian estimates (with arbitrarily small losses in the exponent) and positive long-time kernel bounds are available. Extending these geometric hypotheses and determining whether the threshold can be improved are natural further questions. A full novelty assessment against the literature is needed before submission.

\end{document}